\documentclass[11pt,a4paper,twoside,reqno]{article}
\usepackage[a4paper,margin=1in]{geometry}
\usepackage{amsmath,amssymb,amsthm}
\usepackage[hidelinks]{hyperref}

\newtheorem{theorem}{Theorem}
\newtheorem{lemma}[theorem]{Lemma}
\newtheorem{corollary}[theorem]{Corollary}
\theoremstyle{definition}
\newtheorem{example}[theorem]{Example}
\theoremstyle{remark}
\newtheorem{remark}[theorem]{Remark}

\newcommand{\R}{\mathbb{R}}
\newcommand{\C}{\mathbb{C}}
\newcommand{\GL}{\mathrm{GL}}
\newcommand{\sgn}{\operatorname{sgn}}

\title{\textbf{Multiplicative neighbourhoods and the topology of $\GL(n,\R)$: an interval-only approach}}
\author{Javvadi Jagannadha Suri\thanks{Department of Information Technology, Indian Institute of Information Technology Allahabad, Prayagraj, India. \texttt{Email: iit2024208@iiita.ac.in}}
\and Hemant Kumar\thanks{Department of Applied Sciences, Indian Institute of Information Technology Allahabad, Prayagraj, India. \texttt{Email: rss2022503@iiita.ac.in} (corresponding author)}}
\date{}

\begin{document}
\maketitle

\begin{abstract}
The usual proof that the invertible matrices form an open subset of $M_n(\R)$ is a single line: the determinant is continuous. We give a proof that uses only open intervals and finite sums, working term by term in the Leibniz expansion of the determinant.
\end{abstract}



\section{Introduction}

Let $M_n(\R)$ carry the Euclidean metric $d(A,B)=\bigl(\sum_{i,j}(a_{ij}-b_{ij})^2\bigr)^{1/2}$, and let $\GL(n,\R)=\{A:\det A\neq 0\}$. Two facts are used constantly in analysis, geometry and numerical linear algebra:
\begin{enumerate}
\item[(O)] $\GL(n,\R)$ is open in $M_n(\R)$;
\item[(D)] $\GL(n,\R)$ is dense in $M_n(\R)$.
\end{enumerate}
The textbook proof of (O) observes that $\det$ is a polynomial in the entries, hence continuous, so $\GL(n,\R)=\det^{-1}(\R\setminus\{0\})$ is open; see, for instance, \cite[Prop.~3.1]{VPD}, where this is the starting point for a study of compactness and connectedness of the classical matrix groups. A second standard proof, valid in any Banach algebra, uses the Neumann series: if $\|E\|<1/\|A^{-1}\|$ then $A+E$ is invertible \cite[Thm.~9.8]{Rudin}. The usual proof of (D) notes that $\det(A-tI)$ is a nonzero polynomial in $t$, so it has at most $n$ roots, and therefore $A-tI$ is invertible for all small $t\ne 0$.

This note gives proofs that use nothing beyond the order properties of $\R$, open intervals and finite sums. We do not use continuity of polynomials, norms of inverses, eigenvalues or root counting. The aim is partly pedagogical. A student who has just met $\varepsilon$-balls can follow every step and see \emph{why} a small perturbation cannot destroy invertibility: each term of the determinant either keeps its sign and changes by a controlled factor, or it contains a near-zero entry and is negligible. Both arguments give explicit radii as a by-product. Two ideas are involved.

\begin{itemize}
\item \textbf{Multiplicative neighbourhoods.} If every nonzero entry $m$ of a matrix is moved only inside $\bigl((1-\rho)m,(1+\rho)m\bigr)$, then no entry changes sign. So no term of the Leibniz expansion that avoids the zero entries changes sign, and each such term changes by a factor in $\bigl((1-\rho)^n,(1+\rho)^n\bigr)$.
\item \textbf{Dominant terms.} If $\varphi(t)=c_kt^k+c_{k+1}t^{k+1}+\dots+c_dt^d$ with $c_k\ne 0$, then for $0<|t|<\min\{1,\,|c_k|/\sum_{j>k}|c_j|\}$ the lowest-order term outweighs all the others.
\end{itemize}

The second estimate is a classical lower bound for the moduli of the nonzero roots of a polynomial; compare the Cauchy-type bounds in \cite{Marden,RS}. Our point is only that it combines naturally with the first idea. Sections~\ref{sec:open} and~\ref{sec:dense} prove (O) and (D). Section~\ref{sec:more} applies the same two lemmas to rank, to the components $\GL^{\pm}(n,\R)$, to positive definite matrices, to matrices with distinct eigenvalues, and to $\GL(n,\C)$.

Throughout, ``box'' means a finite product of open intervals. We use repeatedly the following observation: if $x^0\in\R^N$ and $\varepsilon\le\varepsilon_k$ for every $k$, then the Euclidean ball $B(x^0,\varepsilon)$ lies in the box $\prod_k(x^0_k-\varepsilon_k,x^0_k+\varepsilon_k)$, because $|x_k-x^0_k|\le\|x-x^0\|$.

\section{Sign stability: openness}\label{sec:open}

We state the main lemma for an arbitrary real polynomial, since the proof is the same and the generality is used in Section~\ref{sec:more}. Write $f(x)=\sum_{\alpha}c_\alpha x^\alpha$ with $x^\alpha=x_1^{\alpha_1}\cdots x_N^{\alpha_N}$, let $|\alpha|=\alpha_1+\cdots+\alpha_N$, and let $d$ be the degree of $f$. Fix $x^0\in\R^N$ and put
\[
Z=\{k: x^0_k=0\}.
\]
A monomial $c_\alpha x^\alpha$ \emph{meets $Z$} if $\alpha_k>0$ for some $k\in Z$; such monomials vanish at $x^0$. The remaining monomials do not vanish at $x^0$. Let $P$ be the sum of those of their values $c_\alpha(x^0)^\alpha$ that are positive, and $Q$ the sum of the moduli of those that are negative. Then
\[
f(x^0)=P-Q .
\]

\begin{lemma}[Sign stability]\label{lem:sign}
Suppose $f(x^0)>0$, so that $P>Q\ge 0$. Put $\theta=(Q/P)^{1/d}\in[0,1)$ and
\[
\rho=\frac{1-\theta}{2(1+\theta)}\in\Bigl(0,\tfrac12\Bigr],\qquad
K=(1-\rho)^dP-(1+\rho)^dQ,\qquad
R=(1+\rho)^d\!\!\sum_{\alpha\text{ meets }Z}\!\!|c_\alpha|\prod_{k\notin Z}|x^0_k|^{\alpha_k}.
\]
Then $K>0$. Choose $\delta\in(0,1]$ with $\delta R<K$; for instance $\delta=\min\{1,K/(2R)\}$, or $\delta=1$ if $R=0$. Then $f(x)>0$ for every $x$ satisfying
\begin{equation}\label{eq:box}
|x_k-x^0_k|<\rho\,|x^0_k|\ \ (k\notin Z),\qquad |x_k|<\delta\ \ (k\in Z).
\end{equation}
\end{lemma}

\begin{proof}
Since $\theta<1$ we have $\rho<(1-\theta)/(1+\theta)$, so $(1-\rho)/(1+\rho)>\theta$. Hence $(1-\rho)^dP>(1+\rho)^d\theta^dP=(1+\rho)^dQ$, that is, $K>0$.

Let $x$ satisfy \eqref{eq:box}. For $k\notin Z$, the number $x_k$ lies strictly between $(1-\rho)x^0_k$ and $(1+\rho)x^0_k$. So it has the sign of $x^0_k$, and $(1-\rho)|x^0_k|<|x_k|<(1+\rho)|x^0_k|$.

\emph{Monomials not meeting $Z$.} Such a monomial has the same sign at $x$ as at $x^0$, and its modulus changes by a factor between $(1-\rho)^{|\alpha|}\ge(1-\rho)^d$ and $(1+\rho)^{|\alpha|}\le(1+\rho)^d$. So the positive ones add up to at least $(1-\rho)^dP$, and the negative ones have total modulus at most $(1+\rho)^dQ$.

\emph{Monomials meeting $Z$.} Such a monomial contains at least one factor $x_k$ with $k\in Z$. Since $0<\delta\le 1$,
\[
|c_\alpha x^\alpha|\le |c_\alpha|\,\delta^{\sum_{k\in Z}\alpha_k}\,(1+\rho)^{d}\prod_{k\notin Z}|x^0_k|^{\alpha_k}\le \delta\,(1+\rho)^d|c_\alpha|\prod_{k\notin Z}|x^0_k|^{\alpha_k}.
\]
Summing, these monomials have total modulus at most $\delta R$. Therefore
\[
f(x)\ \ge\ (1-\rho)^dP-(1+\rho)^dQ-\delta R\ =\ K-\delta R\ >\ 0. \qedhere
\]
\end{proof}

\begin{corollary}\label{cor:ball}
Let $f(x^0)\neq 0$. Apply Lemma~\ref{lem:sign} to $f$ or $-f$, and set
\[
\varepsilon=\min\bigl(\{\rho|x^0_k|:k\notin Z\}\cup\{\delta\}\bigr).
\]
Then $f$ has the sign of $f(x^0)$ throughout the Euclidean ball $B(x^0,\varepsilon)$. Consequently, the sets $\{f>0\}$, $\{f<0\}$ and $\{f\neq0\}$ are open in $\R^N$.
\end{corollary}

\begin{proof}
If $\|x-x^0\|<\varepsilon$, then $|x_k-x^0_k|<\varepsilon$ for every $k$, so \eqref{eq:box} holds.
\end{proof}

\begin{theorem}\label{thm:open}
$\GL(n,\R)$ is open in $M_n(\R)$. Explicitly, let $M=(m_{ij})$ with $\det M\neq 0$. Let $P$ and $Q$ be the sums of the moduli of the positive and negative nonzero terms $\sgn(\sigma)\prod_i m_{i\sigma(i)}$ of $\pm\det M$, the sign chosen so that $P>Q$. Let $Z=\{(i,j):m_{ij}=0\}$. With $d=n$, define $\rho,K,\delta$ as in Lemma~\ref{lem:sign}, where
\[
R=(1+\rho)^n\sum_{\sigma:\ (i,\sigma(i))\in Z\text{ for some }i}\ \ \prod_{i:\,(i,\sigma(i))\notin Z}|m_{i\sigma(i)}|.
\]
Then every $N$ with $d(M,N)<\min\bigl(\{\rho|m_{ij}|:m_{ij}\ne0\}\cup\{\delta\}\bigr)$ is invertible, and $\det N$ has the same sign as $\det M$.
\end{theorem}

\begin{proof}
Apply Corollary~\ref{cor:ball} to $f=\det$, viewed as a polynomial in the $N=n^2$ entries. Every monomial of $\det$ is a term $\sgn(\sigma)\prod_i x_{i\sigma(i)}$ of degree $n$ with coefficient $\pm1$.
\end{proof}

\begin{remark}
For a matrix with no zero entries we have $Z=\emptyset$, $R=0$, and the proof reduces to the multiplicative argument alone. If moreover all terms have the same sign, then $Q=0$ and $\rho=\tfrac12$. These are exactly the cases one meets first when trying to prove (O) by hand. The lemma shows that they are not separate cases but one estimate.
\end{remark}

\begin{example}
Let $M=\begin{pmatrix}1&1\\0&1\end{pmatrix}$. The identity permutation gives the term $m_{11}m_{22}=1$, and the transposition gives $-m_{12}m_{21}$, which meets the zero entry. So $P=1$, $Q=0$, $\rho=\tfrac12$, $K=\tfrac14$ and $R=\tfrac94|m_{12}|=\tfrac94$, hence $\delta=\tfrac1{18}$ and $\varepsilon=\tfrac1{18}$. The Neumann-series radius $1/\|M^{-1}\|_2=2/(1+\sqrt5)\approx0.618$ is larger. The interval method trades sharpness for elementarity, and its radius is computed from the entries of $M$ alone, without inverting $M$.
\end{example}

\section{Dominant terms: density}\label{sec:dense}

\begin{lemma}[Dominant lowest-order term]\label{lem:dom}
Let $\varphi(t)=\sum_{j=k}^{d}c_jt^j$ with complex coefficients and $c_k\neq0$, and let $S=\sum_{j>k}|c_j|$. Put $\tau=\min\{1,|c_k|/S\}$, with $\tau=1$ if $S=0$. Then $\varphi(t)\neq0$ for $0<|t|<\tau$. If the $c_j$ and $t$ are real, then $\varphi(t)$ has the sign of $c_kt^k$.
\end{lemma}

\begin{proof}
For $0<|t|<\tau\le1$ and $j>k$ we have $|t|^j\le|t|^{k+1}$. Hence
\[
\Bigl|\sum_{j>k}c_jt^j\Bigr|\le|t|^{k+1}S<|t|^k|c_k|=|c_kt^k|,
\]
so the lowest-order term cannot be cancelled.
\end{proof}

This is precisely the mechanism that controls the zero entries in Lemma~\ref{lem:sign}, where the role of $c_kt^k$ is played by the constant $K$.

\begin{theorem}\label{thm:dense}
$\GL(n,\R)$ is dense in $M_n(\R)$. Explicitly, let $A\in M_n(\R)$ and write
\[
\det(A+tI)=\sum_{j=0}^n c_j\,t^j,\qquad c_j=E_{n-j}(A),
\]
where $E_r(A)$ is the sum of the $r\times r$ principal minors of $A$ and $E_0=1$. Let $k$ be the least index with $c_k\neq0$; it exists because $c_n=1$. Then $A+tI\in\GL(n,\R)$ whenever $0<|t|<\tau=\min\{1,|c_k|/\sum_{j>k}|c_j|\}$. Since $d(A,A+tI)=|t|\sqrt n$, every ball $B(A,\varepsilon)$ contains the invertible matrix $A+tI$ for any $t$ with $0<|t|<\min\{\tau,\varepsilon/\sqrt n\}$.
\end{theorem}

\begin{proof}
The expansion of $\det(tI+A)$ in powers of $t$ is standard. Expanding each column of $tI+A$ as $te_j+a_j$ and using multilinearity gives the coefficients $E_{n-j}(A)$. Then apply Lemma~\ref{lem:dom} to $\varphi(t)=\det(A+tI)$.
\end{proof}

Theorems~\ref{thm:open} and~\ref{thm:dense} together say that the singular matrices form a closed set with empty interior.

\begin{remark}
The radius $\tau$ is a lower bound for the smallest nonzero $|\lambda|$ among the eigenvalues $\lambda$ of $A$, because the nonzero roots of $\det(A+tI)$ are the numbers $-\lambda$. It is computed from principal minors alone. If $A$ is invertible, then $k=0$, and the theorem also shows that $A+tI$ stays invertible for $|t|<\tau$.
\end{remark}

\section{Further applications}\label{sec:more}

Each result below is standard. The point is that each follows from Lemma~\ref{lem:sign} and/or Lemma~\ref{lem:dom} in a few lines, with explicit radii.

\subsection*{4.1 The two components $\GL^{\pm}(n,\R)$}
By Corollary~\ref{cor:ball} applied to $\det$ and $-\det$, both $\GL^+(n,\R)=\{\det>0\}$ and $\GL^-(n,\R)=\{\det<0\}$ are open. Both are nonempty (take $I$ and $\mathrm{diag}(-1,1,\dots,1)$), they are disjoint, and their union is $\GL(n,\R)$. So $\GL(n,\R)$ is disconnected. In fact $\GL^{+}(n,\R)$ and $\GL^{-}(n,\R)$ are path connected, so they are exactly the two path components of $\GL(n,\R)$; Gupta and Mishra \cite[Cor.~3.6]{VPD} give an elementary proof via the polar decomposition and the path connectedness of $SO(n)$. Theorem~\ref{thm:open} gives more: on the ball it constructs, $\det$ keeps its sign as well as staying nonzero.

\subsection*{4.2 Rank}
\begin{theorem}
For $1\le r\le\min(m,n)$, the set $\{A\in M_{m\times n}(\R):\operatorname{rank}A\ge r\}$ is open. The set of full-rank $m\times n$ matrices is open and dense.
\end{theorem}
\begin{proof}
We have $\operatorname{rank}A\ge r$ if and only if some $r\times r$ minor $\mu$ of $A$ is nonzero. Since $\mu$ is a polynomial in the entries, Corollary~\ref{cor:ball} gives a ball around $A$ on which $\mu\ne0$. For density, suppose $m\le n$, the other case being symmetric. Let $J=[I_m\ 0]$ and let $\varphi(t)$ be the determinant of the first $m$ columns of $A+tJ$. Then $\varphi$ is monic of degree $m$, and Lemma~\ref{lem:dom} gives $\varphi(t)\ne0$ for all small $t\neq0$, while $d(A,A+tJ)=|t|\sqrt m$.
\end{proof}
In particular, rank is lower semicontinuous: it cannot drop under small perturbations.

\subsection*{4.3 Positive definite matrices}
Identify the symmetric matrices $\mathrm{Sym}_n(\R)$ with $\R^{n(n+1)/2}$. By Sylvester's criterion \cite{HJ}, a symmetric matrix is positive definite if and only if its leading principal minors $\Delta_1,\dots,\Delta_n$ are all positive. Each $\Delta_r$ is a polynomial in the entries. Applying Corollary~\ref{cor:ball} to each $\Delta_r$ and taking the smallest of the $n$ radii, we find that the positive definite matrices form an open subset of $\mathrm{Sym}_n(\R)$.

\subsection*{4.4 Complex matrices and distinct eigenvalues}
Lemma~\ref{lem:sign} is about real signs, but it reaches complex matrices by a simple device. If $F$ is a complex polynomial in the entries of $A\in M_n(\C)\cong\R^{2n^2}$, then $|F|^2=(\operatorname{Re}F)^2+(\operatorname{Im}F)^2$ is a \emph{real} polynomial in the real and imaginary parts of the entries, and $F\ne0$ exactly where $|F|^2>0$. With $F=\det$ this shows that $\GL(n,\C)$ is open. Theorem~\ref{thm:dense} carries over verbatim, because Lemma~\ref{lem:dom} allows complex coefficients, so $\GL(n,\C)$ is also dense.

Next, let $\mathrm{Disc}(A)$ be the discriminant of the characteristic polynomial of $A$. It is a polynomial in the entries of $A$, and it is nonzero exactly when $A$ has $n$ distinct eigenvalues in $\C$. Let $\mathcal D_n$ be the set of matrices with $\mathrm{Disc}(A)\ne 0$.

\begin{theorem}
$\mathcal D_n$ is open and dense in $M_n(\C)$, and $\mathcal D_n\cap M_n(\R)$ is open and dense in $M_n(\R)$. Consequently, the diagonalizable matrices are dense in $M_n(\C)$.
\end{theorem}
\begin{proof}
Openness follows from the $|F|^2$ device in $M_n(\C)$, and from Corollary~\ref{cor:ball} directly in $M_n(\R)$, where $\mathrm{Disc}$ has real values. For density, fix $A$ and let $D=\mathrm{diag}(1,2,\dots,n)$. The function $\varphi(t)=\mathrm{Disc}\bigl(A+t(D-A)\bigr)$ is a polynomial in $t$ with $\varphi(1)=\mathrm{Disc}(D)\ne0$, so $\varphi\not\equiv0$. Lemma~\ref{lem:dom}, applied at its lowest-order nonzero coefficient, gives $\varphi(t)\ne0$ for small $t\ne0$, while $d\bigl(A,A+t(D-A)\bigr)=|t|\,d(A,D)$. A matrix with $n$ distinct eigenvalues is diagonalizable.
\end{proof}
Over $\R$, diagonalizability means having $n$ \emph{real} eigenvalues, and that property is not dense: a rotation by $\pi/2$ has no real eigenvalue, and neither does any small perturbation of it.

\subsection*{4.5 Two classical consequences}
Density lets one transfer polynomial identities from a dense set to all matrices. The zero set of a polynomial is closed: its complement is open by Corollary~\ref{cor:ball}. Hence a polynomial that vanishes on a dense set vanishes everywhere.
\begin{itemize}
\item \emph{Cayley--Hamilton.} Each entry of $\chi_A(A)$ is a polynomial in the entries of $A$. It vanishes when $A$ is diagonalizable, hence on the dense set $\mathcal D_n$, hence everywhere.
\item \emph{$\chi_{AB}=\chi_{BA}$.} If $A$ is invertible, then $BA=A^{-1}(AB)A$, so the identity holds. Both sides have coefficients that are polynomials in the entries of $(A,B)$, and $\GL(n)\times M_n$ is dense in $M_n\times M_n$ by Theorem~\ref{thm:dense}. Hence the identity holds for all $A$ and $B$. Williamson \cite{Williamson} gives a direct argument valid over any field and points out that the density route is tied to $\R$ or $\C$.
\end{itemize}

In the conclusion, we observe that the proofs above are not shorter than ``$\det$ is continuous''. Their merit is that they make the mechanism visible. Each term of the determinant is either sign-locked by the multiplicative neighbourhoods, or it is dominated because it contains a near-zero entry. Every constant is computed from the entries of the matrix. The same two lemmas give openness and density at once, together with the corresponding facts about rank, $\GL^{\pm}$, positive definiteness and simple spectrum. We have not found Lemma~\ref{lem:sign}, with its multiplicative neighbourhoods, in the expository literature we searched, although its ingredients are elementary and some version may well be folklore. The radii obtained are not sharp; compare the Neumann-series radius $1/\|A^{-1}\|$ and the perturbation bounds of Ipsen and Rehman \cite{IR}.

\section*{Acknowledgements}
The interval argument for the openness of $\GL(n,\R)$ was first presented by the first author, a second-year B.Tech.\ (Information Technology) student, as a presentation assignment in the minor course \emph{Introduction to Topology} at the Indian Institute of Information Technology Allahabad. The authors thank \emph{Dr. Abdullah Bin Abu Baker} (course instructor) for the course and for encouraging this work, and the Departments of Information Technology and Applied Sciences, IIIT Allahabad, for their support and resources.

\end{document}